\documentclass[11pt]{amsart}
\usepackage[cm]{fullpage}
\usepackage{amssymb,amsmath,amsthm,amscd,mathrsfs,graphicx}
\usepackage[cmtip,all]{xy}
\usepackage{pb-diagram}
\usepackage{tikz}

\numberwithin{equation}{section}

\newtheorem{theorem}{Theorem}[section]

\newcommand{\Div}{\operatorname{div}}
\newcommand{\Om}{\Omega}
\newcommand{\R}{\mathbb{R}}

\newcommand{\ov}[1]{\overline{#1}}

\newcommand{\ve}{\varepsilon}

\theoremstyle{definition}

\theoremstyle{remark}

\begin{document}
	\bibliographystyle{amsplain}

	\title{The  $\boldsymbol{p}$-Laplacian  evolution equation \\ and power concavity}
	
	\author[A. Chau]{Albert Chau}
\address{Department of Mathematics, The University of British Columbia, 1984 Mathematics Road, Vancouver, B.C.,  Canada V6T 1Z2} 
\author[B. Weinkove]{Ben Weinkove}
\address{Department of Mathematics, Northwestern University, 2033 Sheridan Road, Evanston, IL 60208, USA}

\dedicatory{Dedicated to YanYan Li on the occasion of his 65th birthday}

\thanks{Research supported in part by  NSERC grant $\#$327637-06, NSF grant DMS-2348846 and the Simons Foundation}

	\vspace{-20pt}

\begin{abstract} We investigate the preservation of $\alpha$-concavity for solutions of the $p$-Laplacian evolution equation.  We give a new three-point maximum principle proof of the result of K.-A. Lee that $(p-1)/p$-concavity of the pressure is preserved.  We also give examples to show that $\alpha$-concavity can be instantaneously broken for all other values of $\alpha$ in the unit interval, extending a result of Ishige-Salani-Takatsu. \end{abstract}
	\maketitle
	
	\section{Introduction}

	The preservation of concavity or convexity along parabolic equations is a well-studied question.
 Let $f$ be a positive function on a convex domain $\Omega\subset\R^n$.  For $\alpha>0$, we say that $f$ is
$\alpha$-concave if $f^\alpha$ is concave.  This condition becomes weaker as
$\alpha$ decreases: $\alpha$-concavity implies $\beta$-concavity whenever
$0\leq\beta<\alpha$, where $0$-concavity, also called log-concavity, means
that $\log f$ is concave.  

For the heat equation on a fixed convex domain with homogeneous Dirichlet boundary conditions, log-concavity is preserved by
the classical theorem of Brascamp-Lieb \cite{BrascampLieb}.  For extensions of this result see \cite{IST20, IST24}; for works on 
 quasiconcavity (convex superlevel sets) in the setting of convex domains and convex rings, see \cite{Bo, ChauWeinkoveHeat, ChauWeinkoveStrong, DK1, DK2, IS1}. 

For moving-boundary problems, a model equation is the one-phase Stefan
problem.  The authors constructed smooth $\alpha$-concave initial data,
for every $0\leq\alpha<\frac12$, whose free boundary becomes nonconvex
instantaneously \cite{ChauWeinkoveStefan}.  Along
a flat portion of the initial boundary, a strongly convex normal derivative
causes the boundary velocity to bend the boundary in the wrong direction.

The  porous medium equation provides another example. 
In one space dimension, B\'enilan and V\'azquez \cite{BenilanVazquez} proved preservation of
ordinary pressure concavity.  In higher dimensions,
Daskalopoulos-Hamilton-Lee \cite{DaskalopoulosHamiltonLee} proved preservation of root concavity of the
pressure, namely $\alpha=\frac12$, under smoothness and nondegeneracy
hypotheses (recently Yu \cite{Yu} proved an analogous result for root \emph{convexity}).  Ishige and Salani \cite{IshigeSalani} subsequently
found a free-boundary counterexample for some small positive $\alpha$.  The authors \cite{ChauWeinkovePME} then obtained the sharp picture in
the range $0\leq\alpha\leq1$: in dimension two, for every
\[
0\leq \alpha\leq1,\qquad \alpha\ne\frac12,
\]
they constructed initial data for which $\alpha$-concavity is lost
instantaneously at an interior point. In particular, this resolved the
question of V\'azquez concerning preservation of ordinary pressure
concavity \cite{Vazquez}. In addition, for every
$0\leq\alpha<\frac12$ they also produced instantaneous loss of convexity of
the free boundary \cite{ChauWeinkovePME}.   Shen-Talla  \cite{ShenTalla} gave higher-dimensional examples.

This note investigates analogous results for the 
$p$-Laplacian evolution equation in the slow-diffusion range $p>2$.  This is 
 the degenerate parabolic equation for $u \ge 0$ on $\mathbb{R}^n$ given by
\begin{equation}\label{plaplace}
u_t=\Delta_pu, \quad p>2,
\end{equation}
where
\begin{equation} \label{formula}
\Delta_pu:=\Div(|\nabla u|^{p-2}\nabla u)=  | \nabla u|^{p-2} \Delta u + (p-2) |\nabla u|^{p-4} u_i u_j u_{ij}.
	\end{equation}
This equation can be used to ``non-linearize'' the usual heat equation, the limiting case $p=2$.  Like the porous medium equation, the $p$-Laplacian evolution equation (\ref{plaplace}) has finite speed of propagation, making it a good model for real-world physical processes, such as diffusion in non-Newtonian fluids.

It is convenient to consider the \emph{pressure} $g$, given by
$$g : = \frac{1}{\beta} u^{\beta}, \quad \text{for } \beta:= \frac{p-2}{p-1},$$
which satisfies the equation
\begin{equation} \label{plaplaceg}
g_t = \beta g \Delta_p g + |\nabla g|^p.
\end{equation} 
Note that (\ref{plaplaceg}) has degeneracies where $g=0$ and $\nabla g=0$.

We consider initial data $g_0 \in C^{\infty}(\ov{\Omega}_0)$ for $\Omega_0$ a bounded domain, with $g_0>0$ on  $\Omega_0$  and $g_0=0$ on the boundary $\partial \Omega_0$ which we assume to be smooth.  Extend $g_0$ to be zero outside $\ov{\Omega}_0$.  In addition, we assume that $|\nabla g_0| > 0$ on $\partial \Omega_0$.  It is well-known that there exists a unique continuous weak solution $g(x,t)$ to (\ref{plaplaceg}) on $\mathbb{R}^n \times [0,\infty)$ \cite{DB, DBH}.  Write
$$\Omega_t = \{ x \in \mathbb{R}^n \ | \ g(x,t) >0 \},$$
and for $T>0$, 
$$K_T = \{ (x,t) \in \mathbb{R}^n \times [0,T] \ | \ x \in \ov{\Omega}_t \}, \quad \Gamma_T = \{ (x,t) \in \mathbb{R}^n \times [0,T] \ | \ x \in \partial \Omega_t \}.$$
The short-time existence results \cite{ChauWeinkovepL, DH, LPV} show that for some $T>0$, the sets $\Omega_t$ have smooth boundaries for $t\in [0,T]$, the set $K_T$ is compact and $g(x,t)$ on $K_T$ is smooth in a neighborhood of $\Gamma_T$ with $|\nabla g| >0$ on $\Gamma_T$. Lee \cite{Lee} proved the following result on the preservation of the $\frac{p-1}{p}$-concavity  of pressure under these assumptions.

\begin{theorem} \label{theorempreservation}
If $\Omega_0$ is convex and $x\mapsto g(x,0)$ is $\frac{p-1}{p}$-concave on $\Omega_0$, then for every $t \in (0,T]$ the set $\Omega_t$ is convex and $x\mapsto g(x,t)$ is $\frac{p-1}{p}$-concave on $\Omega_t$.
\end{theorem}

In Section \ref{sectionpreservation} we give a new  proof of this result using a three-point maximum principle argument.   Korevaar introduced a multi-point maximum principle for convexity  \cite{K83}. Later work of  Huisken  \cite{H98} and Andrews-Clutterbuck \cite{AC09} renewed interest in these methods for parabolic equations.

As in Lee's paper \cite{Lee}, and combining with the smoothness results above, one can let $T\rightarrow \infty$ and conclude a long-time smoothness and concavity result from the same assumptions as 
Theorem \ref{theorempreservation}.  Namely for all $t\in [0,\infty)$, the   solution $x\mapsto g(x,t)$ is $\frac{p-1}{p}$-concave and  smooth in a neighborhood of the boundary of the convex set $\ov{\Omega}_t$, with $|\nabla g|>0$ on $\partial \Omega_t$.

Next, we show that Theorem \ref{theorempreservation} is sharp in the following sense, analogous to the results of \cite{ChauWeinkovePME}.  

The preservation of $\alpha$-concavity may fail in two ways.   The first is instantaneous convexity breaking of the set $\Omega_t$ at the boundary, which can occur when $0\le \alpha < (p-1)/p$.  The second is when the $\alpha$-concavity of $g$ instantaneously fails in the interior, and this can occur for any $\alpha \in [0,1]$ which is not equal to $(p-1)/p$.

\begin{theorem}\label{mainthm}
\ 
\begin{enumerate}
\item For every $0\leq \alpha <\frac{p-1}{p}$, there is a bounded convex domain
$\Omega_0\subset\R^2$ with smooth boundary $\partial \Omega_0$ and  initial data $g_0 \in C^{\infty}(\ov{\Omega}_0)$ vanishing on $\partial \Omega_0$ with the following properties. The function $g_0$ is $\alpha$-concave on $\Omega_0$ and satisfies $|\nabla g_0| >0$ on $\partial \Omega_0$, but  the evolving set $\Omega_t$ under (\ref{plaplaceg}) is not convex for sufficiently small $t>0$.  In particular, for any $\beta \ge 0$, the solution $x\mapsto g(x,t)$ is not $\beta$-concave on $\Omega_t$ for sufficiently small $t>0$.

\item For every
\[
\alpha\in [0,1]\setminus\left\{\frac{p-1}{p}\right\},
\]
there is a bounded convex domain $\Omega_0 \subset\R^2$ with smooth boundary $\partial \Omega_0$ and   initial data $g_0 \in C^{\infty}(\ov{\Omega}_0)$ vanishing on $\partial \Omega_0$ with the following properties.  The function $g_0$ is $\alpha$-concave on $\Omega_0$ and satisfies $|\nabla g_0| >0$ on $\partial \Omega_0$, but for sufficiently small $t>0$, the solution $x \mapsto g(x,t)$ to (\ref{plaplaceg}) is not $\alpha$-concave on $\Omega_t$.
\end{enumerate}
\end{theorem}
	
This result extends that of Ishige-Salani-Takatsu \cite{IST24} who showed that for $\alpha < (p-1)/p$, preservation of the $\alpha$-concavity of $g$ can fail at some time $t>0$.	
	
	We note that convexity breaking at the boundary, in the sense of (1) above, cannot hold for $\alpha >(p-1)/p$ because such $\alpha$-concavity would imply, by Theorem \ref{theorempreservation} that $g$ is $(p-1)/p$ concave and hence  $\Omega_t$ is convex for small times $t$.

We prove parts (1) and (2) of Theorem \ref{mainthm} in Sections \ref{sectionboundary} and  \ref{sectioninterior} respectively.

\bigskip
\noindent	
{\bf Acknowledgements.} \ The authors thank YanYan Li for helpful discussions, encouragement and support and  wish him a  happy birthday!

\bigskip
\noindent	
{\bf AI disclosure.} \ The authors used ChatGPT to help find proofs of the main results and for checking mathematical correctness.  The exposition given here is entirely their own and the authors take full responsibility for the results of the paper. 
	
\section{Preservation of power concavity} \label{sectionpreservation}

In this section we give a proof of Theorem \ref{theorempreservation} using a new three-point maximum principle.  It is convenient to define
$$\gamma:= \frac{p-2}{p},$$
and observe that $\frac{\beta(p-1)}{p} = \gamma$.  Hence the  $\frac{p-1}{p}$-concavity of $g=\frac{1}{\beta} u^{\beta}$ is equivalent to the $\gamma$-concavity of $u$.

For $a,b\ge0$, define 
\begin{equation}\label{Fab}
F(a,b)=\big((a^\gamma+b^\gamma)/2\big)^{1/\gamma}.
\end{equation}
Consider the midpoint condition
\begin{equation}\label{goal}
 u(\ov{x},t) \ge F(u(x_1,t),u(x_2,t)),
\end{equation}
for all $x_1, x_2 \in \Omega_t$ where we write $\ov{x}:=\tfrac12(x_1+x_2)$.  We assume that the inequality (\ref{goal}) holds for $t=0$ and will prove it  for $t \in (0,T]$.  This will prove the theorem, since (\ref{goal}) implies that for any $x_1, x_2 \in \Omega_t$ we have
$$u( \ov{x} , t) \ge F(u(x_1, t), u(x_2, t)) >0,$$
and so the midpoint $\ov{x}$ lies in $\Omega_t$.  This shows that the open set  $\Omega_t$ is midpoint convex and hence convex.  Raising (\ref{goal}) to the power $\gamma$ gives
$$(u \left( \ov{x} , t \right))^{\gamma} \ge \frac{(u(x_1, t))^{\gamma} + (u(x_2, t))^{\gamma}}{2},$$
which implies the $\gamma$-concavity of $u$ as required. 

Assume by contradiction that (\ref{goal}) fails for points $X_1, X_2 \in \Omega_S$ at a time $S$ with $0<S<T$ by an amount $\eta>0$, namely
$$F(u(X_1,S),u(X_2,S)) = u(\ov{X},S) + \eta, \quad \text{with } \ov{X}: = \frac{1}{2} (X_1+X_2).$$

Let $\ve>0$ be a small constant with $0<\ve<\ve_0$, for $\ve_0$ to be determined.  Define $Q_{\ve}$ by
\begin{equation}\label{max}
\displaystyle
 Q_{\ve}:
 =F(u(x_1, t_1),u(x_2,t_2))-u(y, s)
 -\frac{|\ov{x}-y|^2+(t_1-s)^2+(t_2-s)^2}{2\varepsilon}- \frac{\eta s}{2S},
\end{equation}
for variables
$$(x_1, t_1), (x_2, t_2) \in \{ (x, t) \in \mathbb{R}^n \times [0,S] \ | \ x \in \ov{\Omega}_t \},$$
and $(y,s) \in \mathbb{R}^n \times [0,S]$.  Apart from the variable $y$, all the variables of $Q_{\ve}$ range over compact sets. Moreover, as $|y| \rightarrow \infty$ we have $-|\ov{x}-y|^2/2\ve \rightarrow - \infty$.  Hence $Q_{\ve}$ attains a maximum.
If we take $x_1=X_1$, $x_2=X_2$, $t_1=t_2=s=S$ and $y=\ov{X}$ then $Q_{\ve} =\eta/2$ for every $\ve>0$, so the maximum of $Q_{\ve}$ is at least $\eta/2$.

We will obtain a contradiction by considering all possible cases where $Q_{\ve}$ achieves its maximum, and ruling them out under the assumption $\eta>0$.

We begin by ruling out the boundary points. 
First we rule out the case that at the maximum of $Q_{\ve}$, one of the times $t_1, t_2$ or $s$ is equal to zero.  We use a contradiction argument.  Suppose that there exists a sequence $\ve_i \rightarrow 0$ such that at the maximum of each $Q_{\ve_i}$, at least one of the three times  is equal to zero.  

 Then since $F$ is bounded above by $C$, say, and the maximum of $Q_{\ve_i}$ is positive, we must have
\begin{equation} \label{vei}
|\ov{x}-y|^2+(t_1-s)^2+(t_2-s)^2 \le 2C \ve_i.
\end{equation}
Write $(x_{1,i}, t_{1,i})$, $(x_{2,i}, t_{2,i})$ and $(y_{i}, s_i)$ for the points at which the maximum of $Q_{\ve_i}$ is achieved, and by assumption one of $t_{1,i}$, $t_{2,i}$ or $s_i$ is equal to zero.  Then as $i \rightarrow \infty$, the inequality (\ref{vei}) implies that all three times $t_{1,i}$, $t_{2,i}$ and $s_i$ tend to zero.  Moreover, by compactness, after passing to a subsequence we may assume that $x_{1,i}$ and $x_{2,i}$ converge to points $x_{1,\infty}$ and $x_{2,\infty}$ respectively,  in $\ov{\Omega}_0$ and by (\ref{vei}) again, $y_i$ converges to their midpoint $\ov{x}_{\infty}$.

But
$$
\frac{\eta}{2} \le \limsup_{i \rightarrow \infty} Q_{\ve_i} 
\le  F(u(x_{1, \infty},0), u(x_{2, \infty},0)) - u\left( \ov{x}_{\infty}, 0 \right) \le 0,$$
where the last inequality follows from our assumption 
 (\ref{goal}) at $t=0$.  This contradicts the fact that $\eta$ is strictly positive.  Hence by taking $\ve_0>0$ sufficiently small, we may assume that $Q_{\ve}$ does not attain its maximum at a point when one of the times $t_1, t_2, s$ is equal to zero.
 
Next, assume that at the maximum of $Q_{\ve}$, one of the points $x_1$ or $x_2$ lies on its boundary. Without loss of generality assume that $x_1 \in \partial \Omega_{t_1}$.  In other words, $u(x_1, t_1)=0$.  If we also have $u(x_2, t_2)=0$ then $F(u(x_1, t_1), u(x_2, t_2))=0$ and $Q_{\ve} \le0$, a contradiction.  Hence we may assume that $u(x_2, t_2)>0$.  Let $\nu$ be the unit normal at $x_1$ pointing into $\Omega_{t_1}$.  We will vary $x_1$ in the direction of $\nu$ and compute the corresponding variation of $F$.  Define $a:=\beta |\nabla  g(x_1, t_1)| >0$. Then for small $\delta \ge 0$,
$$\beta g(x_1+ \delta \nu, t_1) = a \delta + O(\delta^2).$$
Since $u^{\gamma}= (\beta g)^{(p-1)/p}$, the value of $F$ increases by
\[ 
\begin{split}
\lefteqn{ \left( \frac{ (a\delta + O(\delta^2))^{(p-1)/p} + (u(x_2, t_2))^{\gamma}}{2} \right)^{1/\gamma} - \frac{u(x_2, t_2)}{2^{1/\gamma}} } \\
= {} & \frac{u(x_2, t_2)}{2^{1/\gamma}} \left( 1 + \frac{ (a\delta + O(\delta^2))^{(p-1)/p} }{u(x_2, t_2)^{\gamma}} \right)^{1/\gamma} - \frac{u(x_2, t_2)}{2^{1/\gamma} }, 
\end{split}
\]
which is at least $c \delta^{(p-1)/p}$ for some $c>0$.  On the other hand the term $|\ov{x}-y|^2$ varies by $O(\delta)$ and all the other terms of $Q_{\ve}$ are unchanged.  Since $(p-1)/p<1$ this implies that the variation of $Q_{\ve}$ is positive, contradicting the fact that we are at a maximum of $Q_{\ve}$.

Hence at the maximum of $Q_{\ve}$, the times $t_1, t_2, s$ are all positive and we have $u(x_i, t_i)>0$ for $i=1,2$.  We will write $F$ for $F(u(x_1, t_1), u(x_2, t_2))$.  Recalling (\ref{Fab}), 
write  $F_a, F_b$ and so on, for the partial derivatives of $F$ with respect to $a$ and $b$, evaluated at $a=u(x_1, t_1)$ and $b=u(x_2, t_2)$.  Compute
\begin{equation} \label{Fpd}
\begin{split}
F_a = {} & \frac{1}{2} F^{1-\gamma} a^{\gamma-1}, \quad F_b =  \frac{1}{2} F^{1-\gamma} b^{\gamma-1} \\
F_{aa} = {} & - \frac{1}{4} (1-\gamma) F^{1-2\gamma} a^{\gamma-2} b^{\gamma}, \quad F_{bb} =   - \frac{1}{4} (1-\gamma) F^{1-2\gamma} a^{\gamma} b^{\gamma-2} \\
F_{ab} = {} &  \frac{1}{4} (1-\gamma) F^{1-2\gamma} a^{\gamma-1} b^{\gamma-1}.
\end{split}
\end{equation}

At the maximum of $Q_{\ve}$, compute
\begin{equation} \label{fd}
\begin{split}
0 = {} & (Q_{\ve})_{x_1} = F_a \nabla u(x_1, t_1) - \frac{(\ov{x}-y)}{2\ve} \\
0 = {} & (Q_{\ve})_{x_2} = F_b \nabla u(x_2, t_2) - \frac{(\ov{x}-y)}{2\ve} \\
0 = {} & (Q_{\ve})_y= -\nabla u(y,s) + \frac{\ov{x}-y}{\ve},
\end{split}
\end{equation}
noting that $\nabla u(y,s)$ is well-defined even if $y$ is on $\partial \Omega_s$, since $u= (\beta g)^{1/\beta}$ with $1/\beta>1$ and $g$ is smooth up to $\partial \Omega_s$ in a neighborhood of that boundary.
Observe that when $\ov{x}=y$ then, since $F_a, F_b>0$, the gradient of $u$ vanishes at $x_1, x_2$ and $y$.  This is the degenerate case.  

We first consider the non-degenerate case when $\ov{x}\neq y$.  Since the equation is invariant under rotations, we may assume without loss of generality that $\ov{x}-y$ is in the direction $(1,0, \ldots, 0)$.   The gradient of $u$ is nonzero at $(x_1, t_1)$, $(x_2, t_2)$ and $(y,s)$ and $u$ is strictly positive and smooth at these points.

For $\tau \le 0$, we consider the variations $t_1 \mapsto t_1 + \tau$, $t_2\mapsto t_2+\tau$ and $s \mapsto s+\tau$, and regard $Q_{\ve}$ as a function of $\tau$ near its maximum point.  Then at the maximum $\tau=0$,
$$0 \le (Q_{\ve})_{\tau} = F_a u_t(x_1, t_1)+ F_b u_t (x_2, t_2) - u_t(y,s)- \frac{\eta}{2S},$$
using the fact that $(t_1-s)^2+(t_2-s)^2$ is unchanged under this variation.  From (\ref{fd}) and our assumption on $\ov{x}-y$, the only non-vanishing first derivative of $u$ at all three points  is in the $(1,0, \ldots, 0)$ direction, and hence, recalling (\ref{formula}),
$$u_t = |\nabla u|^{p-2} (\Delta u + (p-2) u_{11}).$$
Then using (\ref{Fpd}) and (\ref{fd}) and the definition of $\gamma$,
\begin{equation} \label{Qtau2}
\begin{split}
0 \le (Q_{\ve})_{\tau} = {} & \frac{1}{2} F^{1-3\gamma} a^{3\gamma-1} \left ( \frac{|\ov{x}-y|}{\ve} \right)^{p-2} \left(  \Delta u(x_1, t_1) + (p-2) u_{11}(x_1, t_1) \right)  \\
{} & +  \frac{1}{2} F^{1-3\gamma} b^{3\gamma-1} \left ( \frac{|\ov{x}-y|}{\ve} \right)^{p-2} \left(  \Delta u(x_2, t_2) + (p-2) u_{11}(x_2, t_2) \right) \\
{} & - \left( \frac{|\ov{x}-y|}{\ve} \right)^{p-2} \left(  \Delta u(y, s) + (p-2) u_{11}(y, s) \right) - \frac{\eta}{2S}.
\end{split}
\end{equation}

Fix a unit vector $e$.  Write $a:= u(x_1, t_1)$ and $b:= u(x_2, t_2)$.  Then for small $h$, we consider the variations 
\[
\begin{split}
x_1 {} & \mapsto x_1 + h \frac{a^{\gamma}}{F^{\gamma}} e \\
x_2 {} & \mapsto x_2 + h \frac{b^{\gamma}}{F^{\gamma}} e \\
y {} & \mapsto y+ he,
\end{split}
\]
and observe that
$$\frac{x_1+x_2}{2} \mapsto \frac{x_1+x_2}{2} + h \left( \frac{a^{\gamma} + b^{\gamma}}{2 F^{\gamma}} \right) e= \frac{x_1+x_2}{2}  + he,$$
so $\ov{x} -y$ is unchanged under this variation.

At the maximum of $Q_{\ve}$ we compute,
\[
\begin{split}
0 \ge D_{ee}Q_{\ve} = {} & F_{aa} \frac{a^{2\gamma}}{F^{2\gamma}} (D_eu(x_1, t_1))^2 + F_{bb} \frac{b^{2\gamma}}{F^{2\gamma}} (D_eu(x_2, t_2))^2 \\
{} & + 2F_{ab} \frac{a^{\gamma} b^{\gamma} } {F^{2\gamma}} (D_eu(x_1, t_1))(D_e u(x_2, t_2)) \\
{} & + F_a  \frac{a^{2\gamma}}{F^{2\gamma}} D_{ee}u (x_1, t_1) + F_b \frac{b^{2\gamma}}{F^{2\gamma}} D_{ee}u (x_2, t_2)   - D_{ee} u(y,s). 
\end{split}
\]
A short calculation, using (\ref{Fpd}) and (\ref{fd}), shows that the sum of the first three terms on the right hand side of this equation vanishes.  Then
\begin{equation} \label{ee}
0 \ge D_{ee}Q_{\ve} = \frac{1}{2} F^{1-3\gamma} a^{3\gamma-1} D_{ee} u(x_1, t_1) + \frac{1}{2} F^{1-3\gamma} b^{3\gamma-1} D_{ee} u(x_2, t_2) - D_{ee} u(y,s).
\end{equation}
Taking a linear combination of the inequalities (\ref{ee}) with $e=e_i$  the standard unit basis vectors in $\mathbb{R}^n$, we obtain
\[
\begin{split}
0 \ge{} & \Delta Q_{\ve} + (p-2) (Q_{\ve})_{11} \\
= {} & \frac{1}{2} F^{1-3\gamma} a^{3\gamma-1} \left(\Delta u(x_1, t_1) + (p-2)u_{11}(x_1, t_1) \right) 
\\{} & + \frac{1}{2} F^{1-3\gamma} b^{3\gamma-1} \left(\Delta u(x_2, t_2) + (p-2)u_{11}(x_2, t_2) \right) \\ {} & - \left(\Delta u(y, s) + (p-2)u_{11}(y,s) \right).
 \end{split}
\]
Dividing (\ref{Qtau2}) by the positive value $(|\ov{x}-y|/\ve)^{p-2}$  we obtain a contradiction since $\eta/2S$ is strictly positive.

It remains to deal with the critical case when $\ov{x}=y$.  In this case, $u$ is not necessarily smooth at the points $(x_1, t_1)$, $(x_2, t_2)$ and $(y,s)$.  However, $u$ is a viscosity solution of $u_t = \Delta_pu$ on $\mathbb{R}^n \times (0,T)$ (see Corollary 4.5 and the discussion preceding Theorem 4.4 in \cite{JLM}), which implies the following.  Assume $\varphi(x,t)$ is a smooth function in a space-time neighborhood of $(x_0,t_0)$  with $t_0 \in (0,T)$ such that $\varphi$ \emph{touches $u$ from above} at $(x_0,t_0)$: 
$$\varphi(x_0, t_0) = u(x_0, t_0), \quad \text{and } \varphi(x, t) \ge u(x,t),$$
for $(x,t)$ sufficiently close to $(x_0, t_0)$ with $t \le t_0$.
Then $\varphi_t - \Delta_p \varphi \le 0$ at $(x_0, t_0)$. By (\ref{formula}), if in addition $\nabla \varphi(x_0, t_0)=0$, then $\varphi_t(x_0, t_0) \le 0$.

Similarly, when $\varphi$ touches $u$ from below at $(x_0, t_0)$, the conclusion when $\nabla \varphi(x_0, t_0)=0$ is $\varphi_t(x_0, t_0) \ge 0$.

First, we vary $(x_1, t_1)$, leaving the points $(x_2, t_2)$ and $(y,s)$ fixed. Write $M$ for the maximum value of $Q_{\ve}$.  Define $\varphi(x,t)$ near $(x_1, t_1)$ by $\varphi(x_1,t_1)=u(x_1, t_1)$ and
\begin{equation} \label{Fphi}
F(\varphi(x,t), u(x_2, t_2)) = M + u(y,s) +\frac{|\frac{x+x_2}{2}-y|^2+(t-s)^2+(t_2-s)^2}{2\varepsilon} + \frac{\eta s}{2S},
\end{equation}
which exists by the implicit function theorem since $F_a>0$.  Moreover, since $$F(u(x,t), u(x_2, t_2)) \le F(\varphi(x,t), u(x_2, t_2))$$ and $F_a>0$ we have $\varphi(x,t) \ge u(x,t)$ near $(x_1, t_1)$.
Differentiating (\ref{Fphi}) with respect to $x$ and evaluating at $(x_1,t_1)$ (recalling $\ov{x}=y$), we have
$F_a \nabla \varphi(x_1, t_1) = 0$ and hence $\nabla \varphi(x_1, t_1)=0$.  Applying the above gives $\varphi_t(x_1, t_1) \le 0$.  Differentiating (\ref{Fphi}) with respect to $t$ and evaluating at $(x_1, t_1)$ gives
\begin{equation} \label{eqn1}
0 \ge F_a \varphi_t = \frac{t_1-s}{\ve}.
\end{equation}
Repeating the same argument above for $(x_2, t_2)$ gives
\begin{equation} \label{eqn2}
0 \ge F_b \varphi_t = \frac{t_2-s}{\ve}.
\end{equation}
Next, we fix $(x_1, t_1)$ and $(x_2, t_2)$ and vary $(y,s)$.  For $(\tilde{y}, \tilde{s})$ close to $(y,s)$,
$$\varphi(\tilde{y}, \tilde{s}) := F(u(x_1, t_1), u(x_2, t_2)) - M - \frac{|\ov{x}-\tilde{y}|^2+(t_1-\tilde{s})^2+(t_2-\tilde{s})^2}{2\varepsilon} - \frac{\eta \tilde{s}}{2S},$$
which satisfies $\varphi (\tilde{y}, \tilde{s}) \le u(\tilde{y}, \tilde{s})$ with equality when $(\tilde{y}, \tilde{s})= (y,s)$.  Then $\nabla \varphi(y,s)=0$ and hence $\varphi_t(y,s) \ge 0$.  Then at $(y,s)$ we have
\begin{equation} 
0 \le \varphi_t =  \frac{t_1-s}{\ve} + \frac{t_2-s}{\ve} - \frac{\eta}{2S},
\end{equation}
a contradiction from (\ref{eqn1}) and (\ref{eqn2}) since $\eta/2S$ is strictly positive.  

This completes the proof of Theorem \ref{theorempreservation}.

\section{Convexity breaking at the boundary} \label{sectionboundary}

In this section we give the proof of part (1) of Theorem \ref{mainthm}.  We begin by constructing $\Omega_0\subset \mathbb{R}^2$ as the set $\{ f>0\}$ of a concave function $f: \mathbb{R}^2 \rightarrow \mathbb{R}$.
Define smooth functions $\rho, \sigma:\mathbb{R} \rightarrow \mathbb{R}$ by
\[
 \rho(s):=\begin{cases}e^{-1/s},&s>0,\\0,&s\leq0,\end{cases}
\]
and
\[
 \sigma(s):=\begin{cases}\displaystyle\int_0^s(s-r)\rho(r)\,dr,&s>0,\\0,&s\leq0.\end{cases}
\]
Then $\sigma'(s) = \int_0^s \rho(r)dr$ and $\sigma''(s) = \rho(s)$.  Moreover, $\sigma(s) >0$ for $s>0$ and $\sigma(s) \rightarrow \infty$ as $s \rightarrow \infty$.  Define a smooth function $f: \mathbb{R}^2 \rightarrow \mathbb{R}$ by
$$f(x,y) := y(1-y) - \sigma(x-1)- \sigma(-x-1),$$
and the open  set $\Omega_0 \subset \mathbb{R}^2$ by
$$\Omega_0 := \{ (x,y) \in \mathbb{R}^2 \ | \ f(x,y)>0 \},$$
In the strip $|x|\le 1$ we have $f=y(1-y)$ which is positive for $y \in (0,1)$, and hence $\Omega_0$ contains $[-1,1] \times (0,1)$.  Observe that $\Omega_0$ is bounded since $(x,y) \in \Omega_0$ implies that $0<y<1$ and $\sigma(x-1)+\sigma(-x-1) <1/4$, whereas $\sigma(x-1)+\sigma(-x-1) \rightarrow \infty$ as $|x|\rightarrow \infty$.

The Hessian of $f$ is negative semi-definite and hence $f$ is concave on $\mathbb{R}^2$ and $\Omega_0$ is convex.  Moreover, the concavity of $f$ together with the fact that $\Omega_0= \{ f>0 \}$ is nonempty implies that $\nabla  f$ does not vanish on the set $ \{ f= 0\} = \partial \Omega_0$.  The implicit function theorem implies that $\partial \Omega_0$ is smooth.

First, assume that $\alpha$ is strictly positive.
Choose $a$ with 
$$a \in \left( \frac{1}{p-1},   \frac{1-\alpha}{\alpha} \right),$$
noting that the assumption $0< \alpha < (p-1)/p$ implies that this interval is nonempty.
Let $C=2+\max_{\overline{\Om}_0}|x|$ and define
\begin{equation}\label{eq:P0}
 g_0(x,y):=\begin{cases} f(x,y)(C+x)^a & \quad (x,y)\in\overline{\Om}_0 \\ 0  & \quad \text{otherwise.} \end{cases}
 \end{equation}
Observe that $g_0$ is smooth up to the boundary and positive in $\Om_0$.  Moreover $g_0$ vanishes on $\partial\Om_0$, and satisfies 
$$ \nabla g_0=(C+x)^a \nabla f,$$
there, 
which never vanishes. 

Write $w:= g^{\alpha}=f^{\alpha} (C+x)^{a\alpha}$.  We will show that $w$ is concave on $\Omega_0$.  Note that
$$f_y = (1-2y), \quad f_{yy} = - 2, \quad f_{xy}=0.$$
Compute
\[
\begin{split}
w_{xx} = {} & \frac{\alpha w}{f} \left( f_{xx} - \frac{1-\alpha}{f} f_x^2 + \frac{2a \alpha f_x}{C+x} + \frac{a(a\alpha-1)f}{(C+x)^2} \right)  \\
= {} &  \frac{\alpha w}{f}  \left( f_{xx} - \frac{1-\alpha}{f} \left( f_x - \frac{a\alpha f}{(1-\alpha) (C+x)} \right)^2 - \frac{af(1-\alpha-a\alpha)}{(1-\alpha)(C+x)^2} \right) \\
w_{xy} = {} & \frac{\alpha w}{f} \left( - \frac{(1-\alpha)(1-2y)}{f} \left( f_x - \frac{a\alpha f}{(1-\alpha) (C+x)} \right) \right) \\
w_{yy} = {} &  \frac{\alpha w}{f} \left( -2 - \frac{1-\alpha}{f} (1-2y)^2 \right),
\end{split}
\]
from which we immediately see that  $w_{yy}<0$.  Moreover,
\[
\begin{split}
w_{xx} w_{yy} - w_{xy}^2 = {} & \left( \frac{\alpha w}{f} \right)^2 \bigg[  \left( 2 + \frac{1-\alpha}{f} (1-2y)^2 \right) \left( -f_{xx} + \frac{af (1-\alpha - a\alpha)}{(1-\alpha)(C+x)^2 } \right) \\
{} & + \frac{2(1-\alpha)}{f} \left( f_x - \frac{a\alpha f}{(1-\alpha)(C+x)} \right)^2 \bigg] >0,
\end{split}
\]
since $f_{xx}\le 0$ and $1-\alpha - a\alpha>0$ by the assumption on $a$.  Hence $g_0$ is $\alpha$-concave on $\Omega_0$.

We now show that the boundary $\partial \Omega_0$ immediately becomes non-convex.  For $|x| \le 1$, recall that $f=y(1-y)$ so the boundary $\partial \Omega_0$ contains the line segment $ \{ (x,0) \in \mathbb{R}^2 \ | \ |x|<1 \}$.   We have
$$\nabla g_0(x,0) = ( 0, (C+x)^a), \quad \text{for } |x|<1.$$
Hence at $t=0$ the boundary moves in the negative $y$-direction with speed $(C+x)^{a(p-1)}$.   Hence for small $x$ and small time $t$, the boundary, to first order, is given by the graph
$$y = -(C+x)^{a(p-1)}t,$$
which is strongly concave as a function of $x$ because $a(p-1)>1$.  Hence the set $\Omega_t$ immediately becomes non-convex. 

It remains to deal with the case of log concavity $\alpha=0$.  In this case we can take $a=1 > 1/(p-1)$, noting that $g_0= (C+x)f$ is immediately log-concave because $C+x$ and $f$ are positive and concave.  This completes the proof of Theorem \ref{mainthm}, (1).

	\section{Interior concavity breaking} \label{sectioninterior}

We prove part (2) of Theorem \ref{mainthm}.
 Fix any $\alpha\in(0,1]\setminus\left\{\frac{p-1}{p}\right\}$.  We will write $w := g^{\alpha}$.  A short calculation shows that if $g$ solves (\ref{plaplaceg}) then  $w$ satisfies 
 \begin{equation} \label{wt}
w_t
=\alpha^{1-p}w^s
\left(\beta\alpha w\Delta_pw + \theta|\nabla w|^p\right),
\end{equation}
where
\[
s:=\frac{(p-1)(1-\alpha)}{\alpha} \ge 0,
\quad \text{and} \quad
\theta:=p-1-(p-2)\alpha>0.
\]
We define initial data $w_0$ in a neighborhood of the origin $(0,0)$ in $\mathbb{R}^2$ by
\[
w_0(x,y)
=C+ax+by-\frac{Kx^2}{2(1-\lambda y)},
\]
for constants $a, b, C, K, \lambda$ to be determined with $C, K>0$ and $b\ne0$. 

In the open half-plane
\[
\mathcal{H} :=\{(x,y)\in\mathbb R^2:1-\lambda y>0\},
\]
which contains $(0,0)$, we have
\[
D^2w_0(x,y)
=-\frac{K}{(1-\lambda y)^3}
\begin{pmatrix}
 (1-\lambda y)^2 &(1-\lambda y)\lambda x\\[2pt]
 (1-\lambda y)\lambda x&\lambda^2x^2
\end{pmatrix}
\leq 0, \]
and hence $w_0$ is concave there.

At the origin,
\[
w_0=C,\qquad \nabla w_0=(a,b),\qquad
D^2w_0=
\begin{pmatrix}
-K&0\\
0&0
\end{pmatrix}.
\]
The only nonzero third- and
fourth-order derivatives there, up to permuting indices, are
\[
(w_0)_{xxy}=-K\lambda,
\qquad
(w_0)_{xxyy}=-2K\lambda^2.
\]
We wish to calculate $w_{yyt}$ at the origin at time $t=0$, by differentiating (\ref{wt}) with respect to $y$ twice.  First, we have at $(0,0)$, for any $m$,
\[
\begin{split}
& w_0^m = C^m, \quad (w_0^m)_y = mC^{m-1}b, \quad (w_0^m)_{yy} = m(m-1) C^{m-2} b^2, \\
& (|\nabla w_0|^m) = (a^2+b^2)^{m/2}, \quad (|\nabla w_0|^m)_y = 0, \quad (|\nabla w_0|^m)_{yy} = 0, \\ 
& (\Delta w_0)= -K, \quad (\Delta w_0)_y = - K\lambda, \quad (\Delta w_0)_{yy} = - 2K\lambda^2, \\
& ((w_0)_i (w_0)_j (w_0)_{ij}) = - a^2K, \quad ((w_0)_i (w_0)_j (w_0)_{ij})_y = - a^2 K \lambda, \\
& ((w_0)_i (w_0)_j (w_0)_{ij})_{yy} = -2a^2 K \lambda^2. 
\end{split}
\]
Then recalling  (\ref{formula}), we have at $(0,0)$,
\[
\begin{split}
&\Delta_p w_0= -K A, \quad  (\Delta_p w_0)_{y} = -K\lambda A, \quad (\Delta_p w_0)_{yy} = -2K\lambda^2 A,
\end{split}
\]
for  $$A:= (a^2+b^2)^{(p-4)/2} (a^2+b^2+(p-2)a^2)>0.$$

Putting this together, we obtain at $(0,0)$ and time $t=0$,
\[
\begin{split}
w_{yyt} = {} & -\alpha^{2-p} \beta C^{s-1} K A \left( (s+1)sb^2 + 2(s+1)Cb\lambda + 2\lambda^2C^2 \right) \\ 
{} & + \alpha^{1-p}\theta s(s-1) C^{s-2} b^2(a^2+b^2)^{p/2}. 
\end{split}
\]
Set 
$$\lambda = -\frac{(1+s)b}{2C},$$
and we obtain after simplifying,
\begin{equation} \label{wyyt}
w_{yyt} = \alpha^{1-p} C^{s-2}b^2 \left( \frac{\alpha \beta CKA(1-s^2)}{2} + \theta s(s-1)  (a^2+b^2)^{p/2} \right).
\end{equation}

If $(p-1)/p<\alpha\leq1$, then $0\leq s<1$.  The first term on the right hand side of
(\ref{wyyt}) is positive and the second  is nonpositive, so $K$ may be chosen
sufficiently large to make $(w_{yyt})>0$.  If
$0<\alpha<(p-1)/p$, then $s>1$.  The signs are reversed, and $K>0$ may be
chosen sufficiently small to obtain the same strict inequality.  Since
$w_{yy}=0$ at this point, we formally have 
\[
w_{yy}(0,0)=ct+o(t)>0
\]
for small positive $t$ and $c>0$, whereas $w_{xx}$ remains close to $-K<0$.
Thus $w$ immediately loses concavity at the origin $(0,0)$.

The case $\alpha=0$ has a similar local calculation.  Set $w=\log g$ and calculate
\[
w_t=e^{(p-1)w}\left( \beta\Delta_pw + (p-1) |\nabla w|^p\right).
\]
Using the same local $w_0$ gives at $(0,0)$ and $t=0$,
\[
\begin{split}
w_{yyt} =  {} & e^{(p-1)C} \bigg( (p-1)^2 b^2 ( - \beta K A +(p-1) (a^2+b^2)^{p/2} )  \\ {} &  - 2(p-1)b \beta K \lambda A - 2\beta K \lambda^2A \bigg).
\end{split}
\]
Choosing
\[
\lambda=-\frac{(p-1)b}{2},
\]
we obtain
\[
w_{yyt}
=e^{(p-1)C}b^2(p-1)^2
\left((p-1)(a^2+b^2)^{p/2}
-\frac{\beta K A}{2}\right).
\]
Thus $K>0$ sufficiently small gives instantaneous loss of
concavity of $w$ at the origin.

For the global construction of the initial data, 
we can use a normalized version of
the cutoff construction in the proof of
\cite[Theorem~1.1]{ChauWeinkovePME}.
For $0<\alpha\leq 1$, let $F_\alpha$ and $\psi$ be the radial
concave function and cutoff used there, rescaled to the unit ball,
with $F_\alpha=1$ near the origin. Write $N:=w_0(0)$ and define
\[
W_\rho(z):
=
N F_\alpha(z/\rho)
+\psi(z/\rho)\bigl(w_0(z)-C\bigr), \quad \text{for } z=(x,y).
\]
For sufficiently small $\rho>0$, the same concavity estimates
show that $W_\rho$ is concave. Moreover, $W_\rho=w_0$ near
the origin, while $g_0=W_\rho^{1/\alpha}$ is smooth up to
$\partial B_\rho(0) \subset \mathbb{R}^2$, vanishes there, and has nonvanishing gradient.
For $\alpha=0$, we use the logarithmic radial profile from the same
construction in \cite{ChauWeinkovePME}, normalized to vanish near the origin.
Thus the local calculation above is unchanged.

  This completes the proof.

\end{document}